\documentclass[preprint,12pt]{elsarticle}

\usepackage{amsmath,amssymb,amsfonts}
\usepackage{algorithmic}
\usepackage{graphicx}
\usepackage{textcomp}
\usepackage{xcolor}

\usepackage{soul}

\newcommand{\vecH}{\mathbf{H}}

\newcommand{\vecT}{\mathbf{T}}

\newcommand{\opcurl}{\textrm{curl}}

\journal{}

\begin{document}

\begin{frontmatter}



\title{An Effective Interface Approach for Multiply Connected Electromagnetic Shields
}

\author[TUWien]{Markus Schöbinger} 
\author[TUWien]{Karl Hollaus}

\affiliation[TUWien]{organization={Institute of Analysis and Scientific Computing, TU Wien},
            addressline={Wiedner Hauptstrasse 8-10}, 
            city={Vienna},
            postcode={1040}, 
            state={},
            country={Austria}}

\begin{abstract}
This work presents an effective material approach which replaces electromagnetic shielding sheets with a two dimensional interface, leaving only a stationary field problem outside the shield. Using cohomology theory, unknown jumps are introduced across each hole in the shield to correctly treat the influence of the topology on the magnetic and electric fields. This allows the method to retain its efficiency and high accuracy while avoiding the need to assume non-physical conductivities inside the holes.
\end{abstract}

\begin{highlights}
\item The nonlinear eddy current problem is solved for a thin shield which is included in the mesh only as an interface.
\item The presented method requires no additional degrees of freedom on that interface despite using only a stationary field formulation.
\item An arbitrary number of holes can be considered in the shield, introducing only one additional degree of freedom per hole.
\end{highlights}

\begin{keyword}
electromagnetic shielding\sep effective material\sep eddy currents\sep multiply connected domains\sep cohomology
\end{keyword}

\end{frontmatter}

\section{Introduction}
Due to the small thickness of electromagnetic shielding sheets compared to their overall dimensions, it is often possible to replace them by a two dimensional interface in the finite element mesh. The influence of the shield is then represented by a suitable interface condition. Early approaches describe the eddy currents in the sheet by a surface current density in terms of a stream function, which allows for a jump of the tangential magnetic field across the sheet \cite{Kameari:81,RodgerAtkinson:87,BiRiHeKomMau:92}. Other methods are based on analytical one dimensional solutions across the thickness \cite{KrahMu:93,MayBed:95,BiBaPrReRi:97,BotChiMan:06,Biro,Ig:19}, frequently combined with a discontinuous magnetic scalar potential outside the sheet \cite{MayBed:95}. For nonlinear materials in the time domain, the field variation across the thickness has been approximated by polynomial \cite{SabGeuDulGys:09} or exponential \cite{de_Sousa_Alves_2021} expansions. In the frequency domain, an effective material based on precomputed solutions of a one dimensional cell problem leads to a particularly efficient interface formulation \cite{CEFCHollSchoebHan:24Shielding,SchoLeuHol:25}.

Due to the complex topologies that can arise in applications, the methods also need to handle shields with holes. If a magnetic scalar potential is used in the non-conducting region, such holes make this region multiply connected, and a purely gradient-based field can no longer satisfy Amp\`ere's law around the conductor \cite{Ren:02,DlotSpecPhysics:13}. The simplest remedy is to fill the holes with a material of low, artificial conductivity \cite{RodgerAtkinson:87}. As shown in \cite{Kap:19}, this is not only non-physical, but can also lead to poorly conditioned equation systems and slow convergence of iterative solvers. In \cite{Ren:02}, the holes are instead filled with a single layer of elements in which the current vector potential $\vecT$ is also used, while $\opcurl\,\vecT=\mathbf{0}$ is imposed in the strong sense. A more general alternative is to enrich the approximation space with a few additional basis functions, namely representatives of the first cohomology group of the insulating region, which can be computed automatically \cite{DlotSpecPhysics:13,Kap:19}.

This work is an extension of the effective interface method presented in \cite{SchoLeuHol:25}, where holes were treated by prescribing an auxiliary conductivity inside the holes. For the reasons above, a more rigorous approach based on cohomology is used instead, which introduces only one additional unknown per hole. Numerical results show an excellent agreement compared to fully resolved reference solutions.

\section{Mathematical Formulations}

\subsection{The $\mathbf{T},\Phi$-$\Phi$-Formulation}

Let $\Omega = \Omega_c \cup \Omega_h \cup \Omega_0$ where $\Omega_c$ is the conducting shielding sheet of thickness $d$ with an arbitrary number of holes which make up $\Omega_h$, and $\Omega_0$ is the surrounding air. The excitation is given by a Biot-Savart field $\vecH_{BS}$. For ease of presentation, the shielding sheet is assumed to be aligned with the $x-y$ plane, with a normal vector in $z$ direction.

The magnetic field strength $\mathbf{H}$ is written as 
\begin{align}\label{eq:TPhi}
\vecH = \vecT - \nabla\Phi + \vecH_{BS}
\end{align}
with the current vector potential $\mathbf{T}$ fulfilling $\opcurl\mathbf{T} = \mathbf{J}$ with the current density $\mathbf{J}$ and the magnetic scalar potential $\Phi$. In order to account for currents flowing around holes, $\vecT$ is defined on $\Omega_c\cup\Omega_h$, but assumed to be constant inside the holes, i.e. in the $i$-th hole $\Omega_{h,i}$ there holds $\mathbf{T}=s_i\mathbf{e}_z$
with an unknown constant $s_i$ and the unit vector in $z$ direction $\mathbf{e}_z$.

The weak formulation of the eddy current problem in the frequency domain is given as: Find $\mathbf{T}\in H(\opcurl ,\Omega_c\cup\Omega_h)$, $\Phi\in H^1(\Omega)$ and $s_i\in\mathbb{C}$ with $i\in\{1,2,\dots,n_h\}$ where $n_h$ is the number of holes, so that
\begin{align}\label{eq:weak}
\begin{split}
\int_\Omega\frac{1}{\sigma}\opcurl\mathbf{T}\cdot\opcurl\mathbf{v} + i\omega\mu(\mathbf{T}-\nabla\Phi)\cdot (\mathbf{v}-\nabla q)\, d\Omega \\
+\sum\limits_{i=1}^{n_h}\int_{\Omega_{h,i}} \left( \mathbf{T} - s_i\mathbf{e}_z \right) \cdot \left( \mathbf{v} - t_i\mathbf{e}_z \right) \, d\Omega \\
= -\int_\Omega i\omega\mu \mathbf{H}_{BS}\cdot (\mathbf{v}-\nabla q)\, d\Omega
\end{split}
\end{align}
for all $\mathbf{v}\in H(\opcurl ,\Omega_c\cup\Omega_h)$, $q\in H^1(\Omega)$ and $t_i\in\mathbb{C}$, where $\sigma$ is the electric conductivity, $i$ the imaginary unit, $\mu$ the magnetic permeability and $\omega$ the angular frequency. This formulation is used for the reference solution.

\subsection{The Effective Interface Formulation}

The goal is to replace the domain $\Omega_c\cup\Omega_h$ with a two dimensional surface $\Gamma$, which is achieved in the geometry by separating the thickness from the other two dimensions. If the thickness of the shield is denoted by $d$ and aligned with the $z$-axis, this yields $\Omega_c = \Gamma_c\times[-d/2,d/2]$ where $\Gamma_c$ is the cross-section of $\Omega_c$ in the $x-y$ plane.

For ease of presentation the theory is developed for this axis-aligned setting, but the same principles can be used for arbitrarily angled and even curved shields by introducing a local coordinate system consisting of two tangential basis vectors aligned with $\Gamma_c$ and a normal vector aligned with the thickness.

Similarly, the holes are decomposed as $\Omega_{h,i} = \Gamma_{h,i}\times[-d/2,d/2]$. The weak formulation (\ref{eq:weak}) then takes the form
\begin{align}\label{eq:weak1}
\begin{split}
&\int_{\Omega_0} i\omega\mu\nabla\Phi\cdot\nabla q\, d\Omega\\
+ &\int_{\Gamma_c}\int_{-\frac{d}{2}}^{\frac{d}{2}} i\omega\mu(\mathbf{T}-\nabla\Phi)\cdot (\mathbf{v}-\nabla q)\, dz\, d\Gamma\\
+ &\int_{\Gamma_c}\int_{-\frac{d}{2}}^{\frac{d}{2}} \frac{1}{\sigma}\opcurl\mathbf{T}\cdot\opcurl\mathbf{v}\, dz\, d\Gamma\\
+\sum\limits_{i=1}^{n_h}&\int_{\Gamma_{h,i}}\int_{-\frac{d}{2}}^{\frac{d}{2}} \left( \mathbf{T} - s_i\mathbf{e}_z \right) \cdot \left( \mathbf{v} - t_i\mathbf{e}_z \right)\, dz\, d\Gamma\\
= -&\int_{\Omega_0} i\omega\mu \mathbf{H}_{BS}\cdot\nabla q\, d\Omega\\
- &\int_{\Gamma_c}\int_{-\frac{d}{2}}^{\frac{d}{2}} i\omega\mu \mathbf{H}_{BS}\cdot (\mathbf{v}-\nabla q)\, dz\, d\Gamma\\
-\sum\limits_{i=1}^{n_h}&\int_{\Gamma_{h,i}}\int_{-\frac{d}{2}}^{\frac{d}{2}} i\omega\mu \mathbf{H}_{BS}\cdot (\mathbf{v}-\nabla q)\, dz\, d\Gamma
\end{split}
\end{align}

The idea is to replace the unknown behavior of the solution across the thickness of the shield with an analytical approximation. This way, integration with respect to $z$ can be carried out, leaving only a formulation on $\Omega_0$ and the two dimensional interface left by collapsing the shield. This is achieved by substituting the solution of a suitable one dimensional cell problem.

Because the shield diverts the magnetic field across its surface, the tangential components of $\vecH$ are dominant. For the sake of approximation, the normal component of $\vecH$ is neglected completely. Furthermore, the variation of $\vecH$ across the thickness is much higher than its variation in the tangential directions. For any arbitrary but fixed $x$ and $y$ coordinates $x_0,y_0$ this allows us to write
\begin{align}\label{eq:H1D}
\mathbf{H}(x_0,y_0,z) &\approx \left(\begin{matrix} H_1(z) \\ H_2(z) \\ 0 \end{matrix}\right) , \quad z\in \left[ -\frac{d}{2},\frac{d}{2}\right] ,\\
\mathbf{J}(x_0,y_0,z) &\approx \left(\begin{matrix} -H_2(z)' \\ H_1(z)' \\ 0 \end{matrix}\right) , \quad z\in \left[ -\frac{d}{2},\frac{d}{2}\right] .
\end{align}

Similar to the approach presented in \cite{SchoLeuHol:25}. The strong formulation of the eddy current problem simplifies to
\begin{align}\label{eq:strong1D}
\begin{split}
-\dfrac{\partial}{\partial z}\rho\dfrac{\partial}{\partial z} H_i(z) +j\omega\mu H_i(z) &=0, \quad z \in \left( -\frac{d}{2},\frac{d}{2}\right) \\
H_i &= H_i^-, \quad z = -\frac{d}{2} \\
H_i &= H_i^+, \quad z = \frac{d}{2}
\end{split}
\end{align}

for $i\in \{ 1,2\}$, with $H_i^\pm$ being given boundary conditions for the tangential components of the magnetic field.

At first, consider only the linear case where the permeability $\mu$ takes a constant value inside the shield. Then, (\ref{eq:strong1D}) has the analytical solution
\begin{align}\label{eq:sol1D}
H_i(z) = c_{i,1} e^{\gamma z} + c_{i,2} e^{-\gamma z} ,
\end{align}
where $\gamma = \sqrt{j\omega\sigma\mu}$, and the constants $c_{i,j}$ with $i,j\in{1,2}$ are given as
\begin{align}\label{eq:cij}
\begin{split}
c_{i,1} &= \frac{H_i^+ e^{\gamma\frac{d}{2}} - H_i^- e^{-\gamma\frac{d}{2}}}{e^{\gamma d} - e^{-\gamma d}} \\
c_{i,2} &= \frac{H_i^- e^{\gamma\frac{d}{2}} - H_i^+ e^{-\gamma\frac{d}{2}}}{e^{\gamma d} - e^{-\gamma d}} .
\end{split}
\end{align}

For two sets of boundary conditions $H_i^\pm$ and $\tilde H_i^\pm$ define the expressions
\begin{align}
\begin{split}
e(H_i^\pm,\tilde H_i^\pm ) &= \int_{-\frac{d}{2}}^{\frac{d}{2}} \mathbf{H}(z)\cdot\mathbf{\tilde H}(z)\, dz\\
l(H_i^\pm,\tilde H_i^\pm ) &= \int_{-\frac{d}{2}}^{\frac{d}{2}} \mathbf{J}(z)\cdot\mathbf{\tilde J}(z)\, dz
\end{split}
\end{align}

where $\mathbf{H},\mathbf{J}$ is the analytic solution of the form (\ref{eq:sol1D}) for the problem (\ref{eq:strong1D}) with boundary conditions $H_i^\pm$, and $\mathbf{\tilde H},\mathbf{\tilde J}$ are similarly related to $\tilde H_i^\pm$. The letters were chosen to illustrate the connection of these expressions to the magnetic energy and the eddy current losses. If $c_{i,j}$ are the constants (\ref{eq:cij}) for the solution $\mathbf{H}$, and $\tilde c_{i,j}$ the respective constants for $\mathbf{\tilde H}$, the expressions $e$ and $l$ can be evaluated by
\begin{align}
\begin{split}
e(H_i^\pm,\tilde H_i^\pm ) = &2d (c_{1,1}\tilde c_{1,2} + c_{1,2}\tilde c_{1,1})\\
&+\frac{1}{2\gamma}(c_{1,1}\tilde c_{1,1} + c_{1,2}\tilde c_{1,2}) (e^{\gamma d} - e^{-\gamma d}) \\
&+2d (c_{2,1}\tilde c_{2,2} + c_{2,2}\tilde c_{2,1}) \\
&+\frac{1}{2\gamma}(c_{2,1}\tilde c_{2,1} + c_{2,2}\tilde c_{2,2}) (e^{\gamma d} - e^{-\gamma d}) \\
l(H_i^\pm,\tilde H_i^\pm ) = &-d\gamma^2 (c_{1,1}\tilde c_{1,2} + c_{1,2}\tilde c_{1,1})\\
&-\frac{\gamma}{2}(c_{1,1}\tilde c_{1,1} + c_{1,2}\tilde c_{1,2}) (e^{-\gamma d} - e^{\gamma d}) \\
&- d\gamma^2 (c_{2,1}\tilde c_{2,2} + c_{2,2}\tilde c_{2,1}) \\
&-\frac{\gamma}{2}(c_{2,1}\tilde c_{2,1} + c_{2,2}\tilde c_{2,2}) (e^{-\gamma d} - e^{\gamma d})
\end{split}
\end{align}

Similarly we define the simple integral expression
\begin{align}
c(H_i^\pm) = \int_{-\frac{d}{2}}^{\frac{d}{2}} \mathbf{H}(z)\, dz
\end{align}

which can be evaluated as
\begin{align}
c(H_i^\pm) = \frac{1}{\gamma}(e^{-\frac{\gamma d}{2}} - e^{\frac{\gamma d}{2}})\left(\begin{matrix} c_{1,1} + c_{1,2} \\ c_{2,1} + c_{2,2} \\ 0 \end{matrix}\right)
\end{align}

Using these definitions, in the weak formulation (\ref{eq:weak1}) we can substitute the cell problem solution inside the shield to obtain
\begin{align}\label{eq:weak2}
\begin{split}
&\int_{\Omega_0} i\omega\mu\nabla\Phi\cdot\nabla q\, d\Omega\\
+ &\int_{\Gamma_c} i\omega\mu e(-\nabla_t\Phi^\pm,-\nabla_t q^\pm ) \, d\Gamma\\
+ &\int_{\Gamma_c} \frac{1}{\sigma} l(-\nabla_t\Phi^\pm,-\nabla_t q^\pm )\, d\Gamma\\
+\sum\limits_{i=1}^{n_h}&\int_{\Gamma_{h,i}}\int_{-\frac{d}{2}}^{\frac{d}{2}} \left( \mathbf{T} - s_i\mathbf{e}_z \right) \cdot \left( \mathbf{v} - t_i\mathbf{e}_z \right)\, dz\, d\Gamma\\
= -&\int_{\Omega_0} i\omega\mu \mathbf{H}_{BS}\cdot\nabla q\, d\Omega\\
- &\int_{\Gamma_c} i\omega\mu \mathbf{H}_{BS}\cdot c(-\nabla_t q^\pm)\, d\Gamma\\
-\sum\limits_{i=1}^{n_h}&\int_{\Gamma_{h,i}}\int_{-\frac{d}{2}}^{\frac{d}{2}} i\omega\mu \mathbf{H}_{BS}\cdot (\mathbf{v}-\nabla q)\, dz\, d\Gamma
\end{split}
\end{align}

where $\nabla_t$ is the gradient restricted to the tangential directions and the $\pm$ sign denotes the evalutations of the respective trial or test function at both sides of the shield. It can be seen that the shield is completely replaced by the interface $\Gamma_c$ already, with only the scalar potential in $\Omega_0$ needed to completely describe the solution inside $\Omega_c$. It only remains to define a similar approximation inside the holes.

Because $\sigma =0$ inside the holes, there holds $\mathbf{J}=\mathbf{0}$. This is achieved by using a constant approximation for $\mathbf{H}$ of the form
\begin{align}\label{eq:H1Dhole}
\mathbf{H}(x_0,y_0,z) &\approx \frac{1}{2}\left(\begin{matrix} H_1^+ + H_1^- \\ H_2^+ + H_2^- \\ 2s_i \end{matrix}\right)  \quad \text{in } \Omega_{h,i} ,
\end{align}

with an unknown $s_i\in\mathbb{C}$ as in (\ref{eq:weak}). To prevent tangential jumps, $H_1^+ = H_1^-$ and $H_2^+ = H_2^-$ are enforced on $\Gamma_{h,i}$ using a penalty term $p\gg 1$. While either $H_i^+$ or $H_i^-$ could be used in (\ref{eq:H1Dhole}), the average is chosen for reasons of symmetry. For brevity, define
\begin{align}
\overline{H_i} = \frac{H_i^+ + H_i^-}{2}.
\end{align}

With this, the final weak interface formulation reads as: Find $\Phi\in H^1(\Omega_0)$ and $s_i\in\mathbb{C}$ with $i\in\{1,2,\dots,n_h\}$ so that
\begin{align}\label{eq:weak3}
\begin{split}
&\int_{\Omega_0} i\omega\mu\nabla\Phi\cdot\nabla q\, d\Omega\\
+ &\int_{\Gamma_c} i\omega\mu e(-\nabla_t\Phi^\pm,-\nabla_t q^\pm ) \, d\Gamma\\
+ &\int_{\Gamma_c} \frac{1}{\sigma} l(-\nabla_t\Phi^\pm,-\nabla_t q^\pm )\, d\Gamma\\
+\sum\limits_{i=1}^{n_h}&\int_{\Gamma_{h,i}} p (\nabla_t\Phi^+ - \nabla_t\Phi^-)\cdot (\nabla_t q^+ - \nabla_t q^-) \, d\Gamma\\
+\sum\limits_{i=1}^{n_h}&\int_{\Gamma_{h,i}} i\omega\mu d (\overline{\nabla_t\Phi}\cdot \overline{\nabla_t q} + s_i t_i)\, d\Gamma\\
= -&\int_{\Omega_0} i\omega\mu\mathbf{H}_{BS}\cdot\nabla q\, d\Omega\\
- &\int_{\Gamma_c} i\omega\mu\mathbf{H}_{BS}\cdot c(-\nabla_t q^\pm)\, d\Gamma\\
-\sum\limits_{i=1}^{n_h}&\int_{\Gamma_{h,i}} i\omega\mu d \mathbf{H}_{BS}\cdot \left(\begin{matrix} \overline{\nabla_t q} \\ t_i \end{matrix}\right)\, d\Gamma
\end{split}
\end{align}
for all $q\in H^1(\Omega_0)$ and $t_i\in\mathbb{C}$ with $i\in\{1,2,\dots,n_h\}$. The magnetic permeability $\mu$ is given as $\mu =\mu_0$ in $\Omega_0$ and on $\Gamma_{h,i}$. On $\Gamma_h$, the constant permeability of the shield is used. As can be seen, only the scalar potential in the outside air domain and one unknown constant per hole have to be solved for.

In $\Omega_0$, the magnetic field is given directly by
\begin{align}
\vecH = - \nabla\Phi + \vecH_{BS} .
\end{align}

For post processing, the analytic approximations (\ref{eq:sol1D}) and (\ref{eq:H1Dhole}) can be used to evaluate the field inside the shield. If only global properties are needed, the total magnetic energy within the shield and the total eddy current losses can be directly evaluated via $\frac{\omega\mu }{2} e(\mathbf{H}_t^\pm,\mathbf{H}_t^{\pm\ast} ) $ and $\frac{1}{2\sigma }l(\mathbf{H}_t^\pm,\mathbf{H}_t^{\pm\ast} ) $, respectively.

In the case of nonlinear materials with $\mu = \mu (\| \mathbf{H}\| )$, (\ref{eq:sol1D}) does not yield an analytic solution of the one dimensional cell problem anymore. The idea is to still use (\ref{eq:sol1D}), but define a suitable effective permeability to still obtain a suitable approximation.

Let $H_i^\pm$ be the boundary conditions of the nonlinear cell problem (\ref{eq:strong1D}) and $\mathbf{H}_{ref}$ its solution, which can be obtained numerically. Let $\mathbf{H}_{fo}$ be a first order approximation which linearly interpolates the boundary conditions, i.e.
\begin{align}
\mathbf{H}_{fo}(z) = \left(\begin{matrix} \overline{H_1} + \frac{z(H_1^+ - H_1^-)}{d} \\ \overline{H_2} + \frac{z(H_2^+ - H_2^-)}{d} \\ 0 \end{matrix}\right) , \quad z\in \left[ -\frac{d}{2},\frac{d}{2}\right] .
\end{align}

Using this $\mathbf{H}_{fo}$, we define a first order permeability $\mu_{fo}$ as
\begin{align}
\mu_{fo} = \frac{1}{d}\int_{-\frac{d}{2}}^{\frac{d}{2}} \mu\left(\| \mathbf{H}_{fo}(z) \|\right)\, dz
\end{align}
which also yields the parameter $\gamma_{fo} = \sqrt{j\omega\sigma\mu_{fo}}$.

As a second step, an effective magnetic field $\mathbf{H}_{eff}$ is defined by substituting $\mu_{fo}$ and $\gamma_{fo}$ in (\ref{eq:sol1D}). Furthermore, let an effective permeability $\mu_{eff}$ be given as
\begin{align}\label{eq:mueff}
\mu_{eff} = \frac{\int_{-\frac{d}{2}}^{\frac{d}{2}} \mu \vecH_{ref}\cdot \vecH_{ref}^\ast\, dz}{\int_{-\frac{d}{2}}^{\frac{d}{2}} \vecH_{eff}\cdot \vecH_{eff}^\ast\, dz} .
\end{align}
This way it holds by definition that
\begin{align}
\frac{\omega}{2}\int_{-\frac{d}{2}}^{\frac{d}{2}} \mu \vecH_{ref}\cdot \vecH_{ref}^\ast\, dz = \frac{\omega}{2}\int_{-\frac{d}{2}}^{\frac{d}{2}} \mu_{eff} \vecH_{eff}\cdot \vecH_{eff}^\ast\, dz ,
\end{align}
i.e. the effective solution leads to the same magnetic energy as the reference solution.

These effective parameters are used in the weak interface formulation (\ref{eq:weak3}) in an iterative scheme: For a given initial solution $\Phi^{old}$ in $\Omega_0$ evaluate the tangential components of $\mathbf{H}^{old}$ on $\Gamma_c$ to obtain boundary conditions $H_i^\pm$, which yield $\mu_{fo},\gamma_{fo}$ and $\mu_{eff}$. Solving (\ref{eq:weak3}) leads to an updated solution $\Phi^{new}$, which yields new boundary conditions and therefore new parameters. This process is iterated until convergence is achieved.

Note that (\ref{eq:mueff}) requires $\mathbf{H}_{ref}$, i.e. the numerical solution of the cell problem. While this is computationally cheap, solving the cell problem for each integration point on $\Gamma_c$ and each nonlinear iteration adds up. To reduce the computational effort, values of $\mu_{eff}$ are precomputed for a wide range of relevant boundary conditions and stored in a lookup table, so its value can be interpolated during the run time. This lookup table depends only on the thickness and material parameters of the shield, so it only has to be calculated once for all geometries using the same kind of shield. A detailed process how to reduce the dimensionality of such a lookup table using symmetries can be found in \cite{SchoHol:26}.

\section{Numerical Example}

\begin{figure}
\begin{center}
\includegraphics[width=0.7\columnwidth]{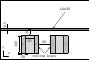}\\
  \includegraphics[width=0.35\columnwidth]{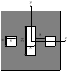} \includegraphics[width=0.35\columnwidth]{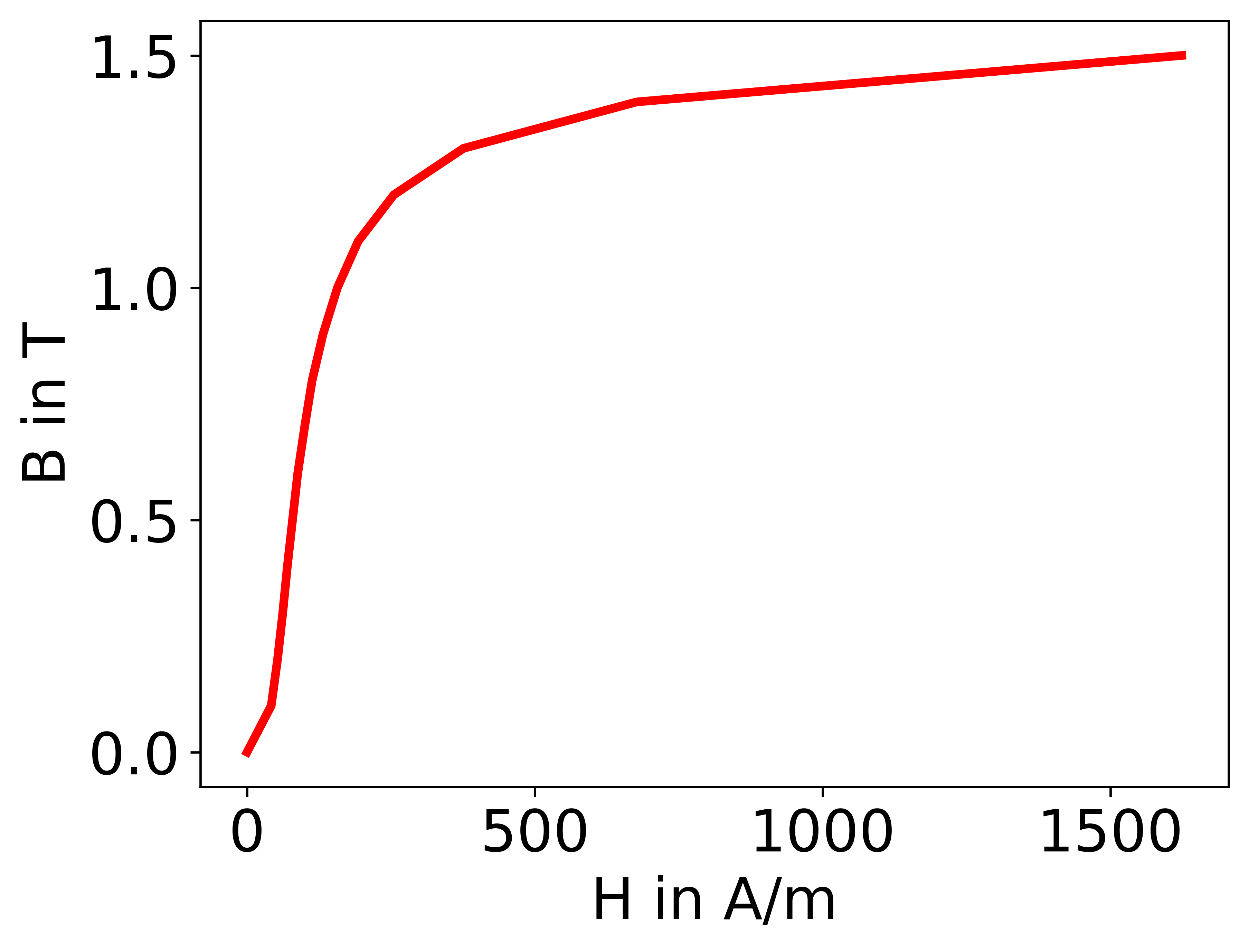}  
\caption{Measurements of the geometry in mm, showing a front view (top) and a top view of the shield (bottom left). The nonlinear BH-curve is shown on the bottom right.}
\label{fig:geometry}
\end{center}
\end{figure}

Consider an electromagnetic shield with three holes over two current loop, see \figurename~\ref{fig:geometry}. For simplicity, we assume the shield to be infinitely large. The far boundary is placed sufficiently far from the coils that the auxiliary boundary condition $\mathbf{H}\times n=\mathbf{0}$ does not have an impact on the results. Furthermore the geometry features two planes of symmetry, so only the quadrant $x,y\ge 0$ needs to be simulated. This allows for the results to be cheaply and easily reproducable.

The material parameters are $\sigma =2$MS/m and a magnetic permeability given by $\mu = 1000\mu_0$ in the linear case, and the BH-curve shown in \figurename~\ref{fig:geometry} for the nonlinear case. The frequency is $f=50$Hz. For the reference solution, the shield is fully resolved in the finite element mesh, while the effective interface solution treats the shield as a two dimensional surface in the mesh. For the given example, the reference solution required $95613$ degrees of freedom, while the effective interface solution suffices with $57423$, which is a reduction of about $40$\%. All simulations were done with the open source software Netgen/NGSolve \cite{netgenngsolve}.

\begin{figure}
\begin{center}
\includegraphics[width=0.95\columnwidth]{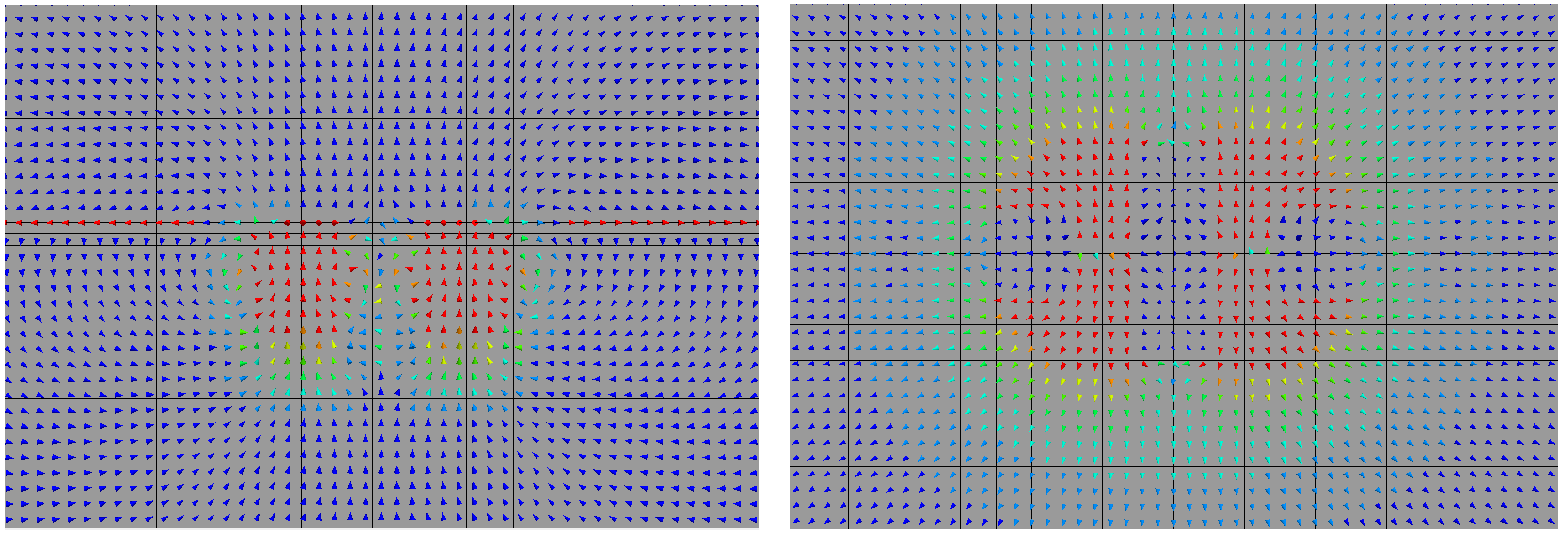}
\caption{The magnetic flux density $\mathbf{B}$ for currents running the same direction, showing a front view (left) and a top view of the shield (right).}
\label{fig:Bsame}
\end{center}
\end{figure}

As a first example, assume a linear material and a current of $30$MA in both coils, going in the same direction, see \figurename~\ref{fig:Bsame}.

\begin{figure}
\begin{center}
\includegraphics[width=0.7\columnwidth]{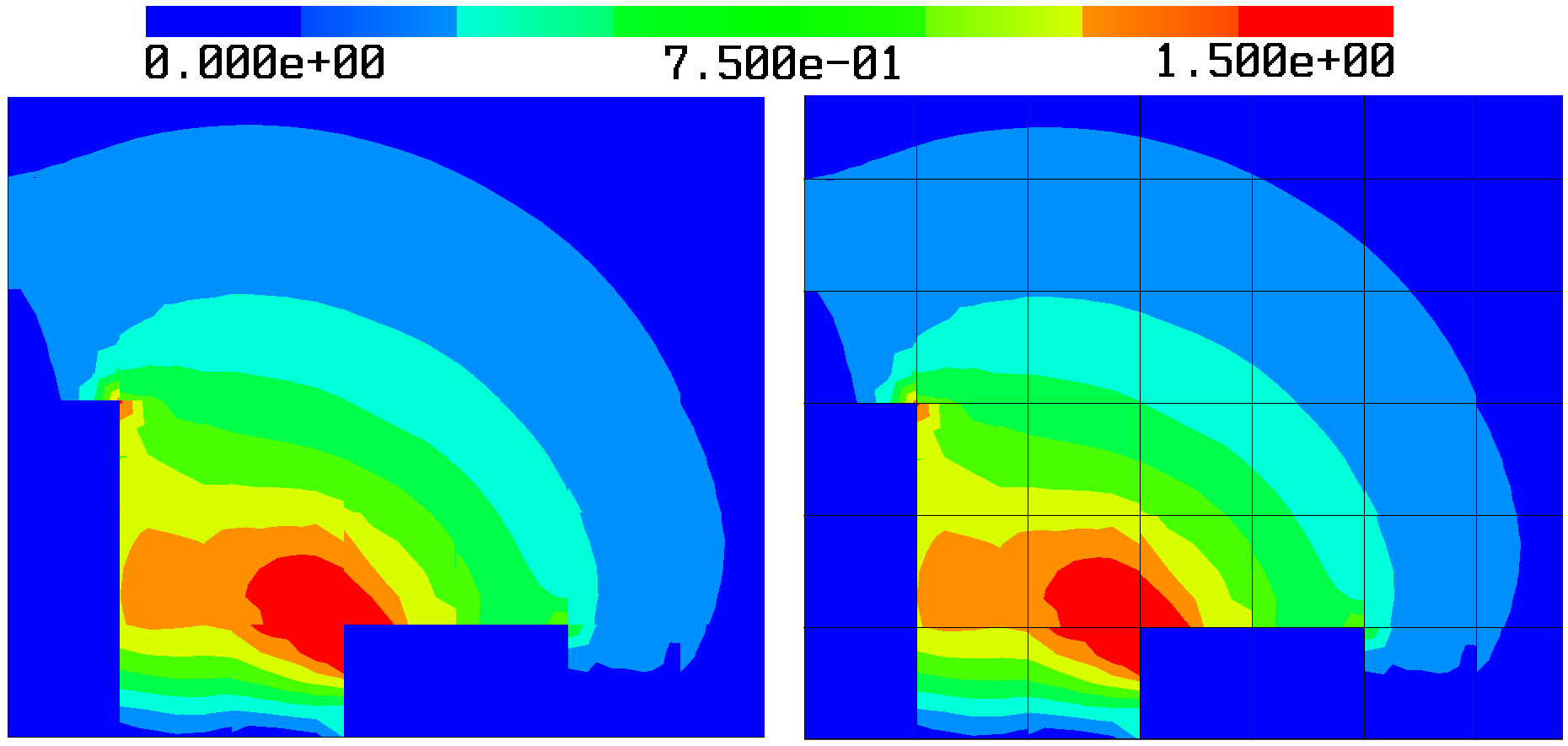}\\
\includegraphics[width=0.7\columnwidth]{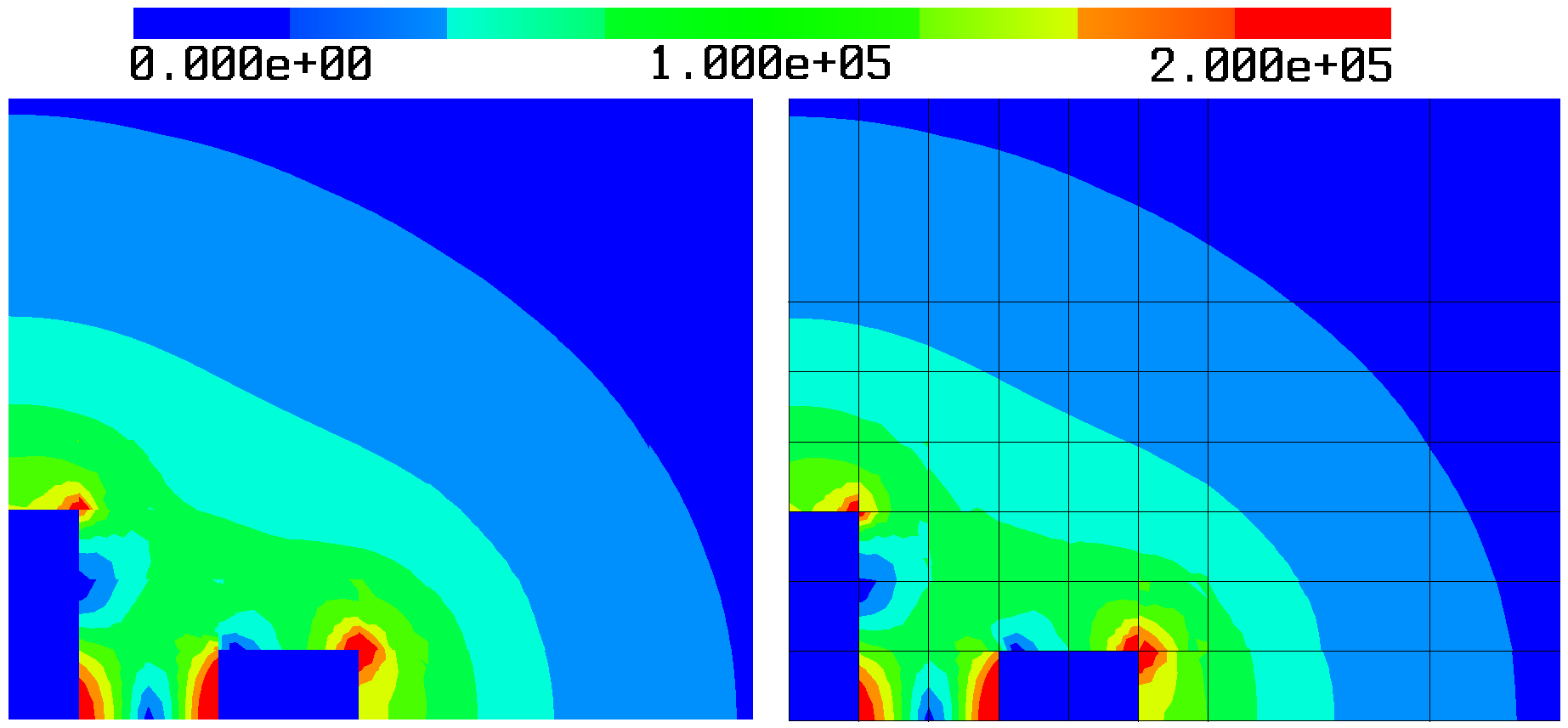}
\caption{The total magnetic flux density $\|\mathbf{B}\|$ in T (top) and the total current density $\|\mathbf{J}\|$ in $A/m^2$ (bottom) for the reference solution (left) and the effective interface solution (right). All results for a linear material, an excitation of 30 MA/$m^2$ and currents running the same direction.}
\label{fig:samedirection_linear}
\end{center}
\end{figure}

The total losses within the shield, given by the reference solution, are $73.41$mW, and the total magnetic energy within the shield is $1.065$VA. By comparison, the effective interface formulation yields total losses of $73.43$mW (an error of $0.03$\%) and a total magnetic energy of $1.063$VA (an error of $0.22$\%). In addition to this excellent agreement, the effective interface solution is also able to reproduce the local fields very well. In \figurename~\ref{fig:samedirection_linear} the evaluation of the analytical approximation (\ref{eq:sol1D}) for the fields $\mathbf{H}$ and $\mathbf{J}$ at $z=0$ is compared to the respective fields for the reference solution in the middle of the shield, showing an excellent agreement also locally.

\begin{figure}
\begin{center}
\includegraphics[width=0.95\columnwidth]{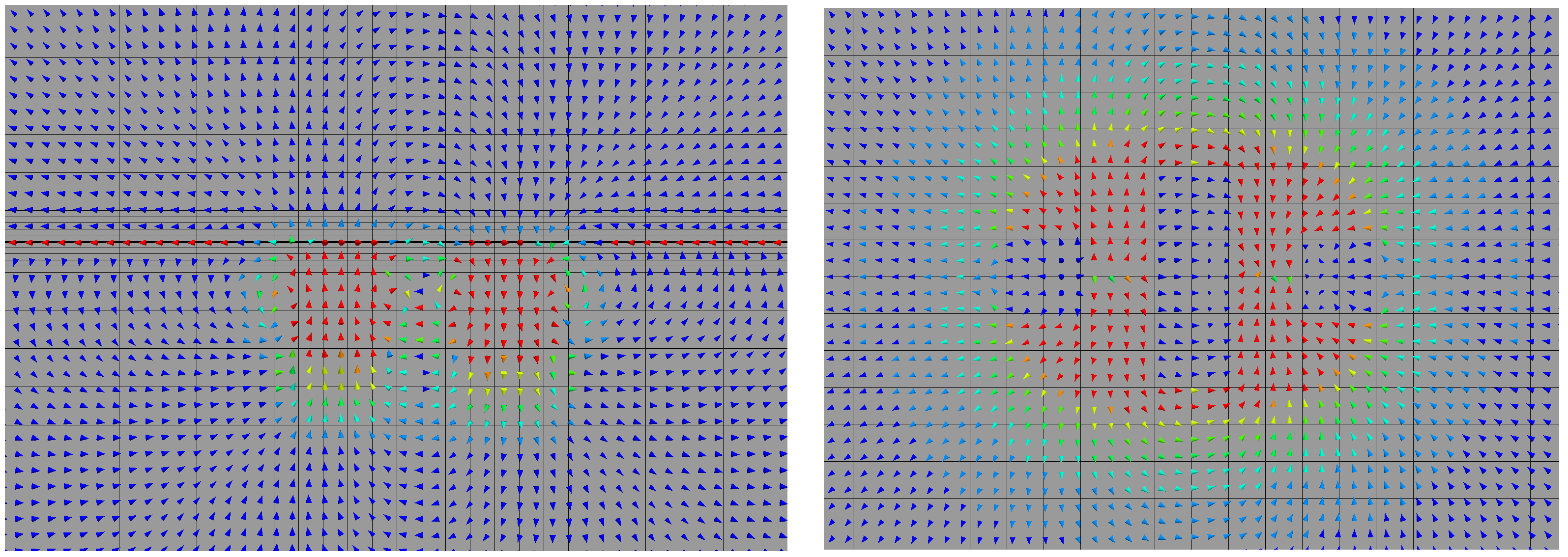}
\caption{The magnetic flux density $\mathbf{B}$ for currents running the same direction, showing a front view (left) and a top view of the shield (right).}
\label{fig:Bdifferent}
\end{center}
\end{figure}

As a second example, assume the currents in the coils to run in opposite directions, see \figurename~\ref{fig:Bdifferent}. This necessitates different boundary conditions to model the changed behavior of the fields.

\begin{figure}
\begin{center}
\includegraphics[width=0.7\columnwidth]{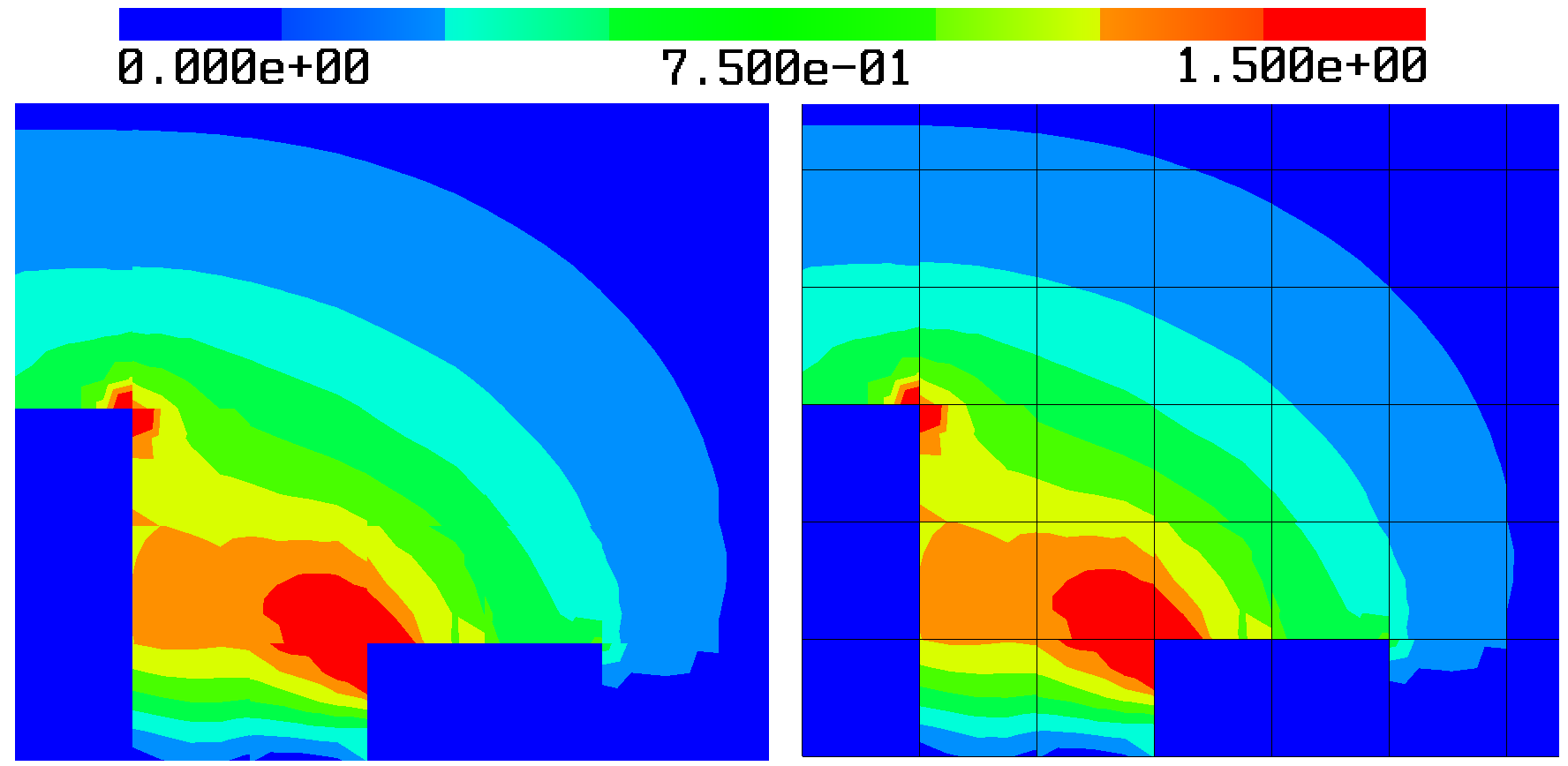}\\
\includegraphics[width=0.7\columnwidth]{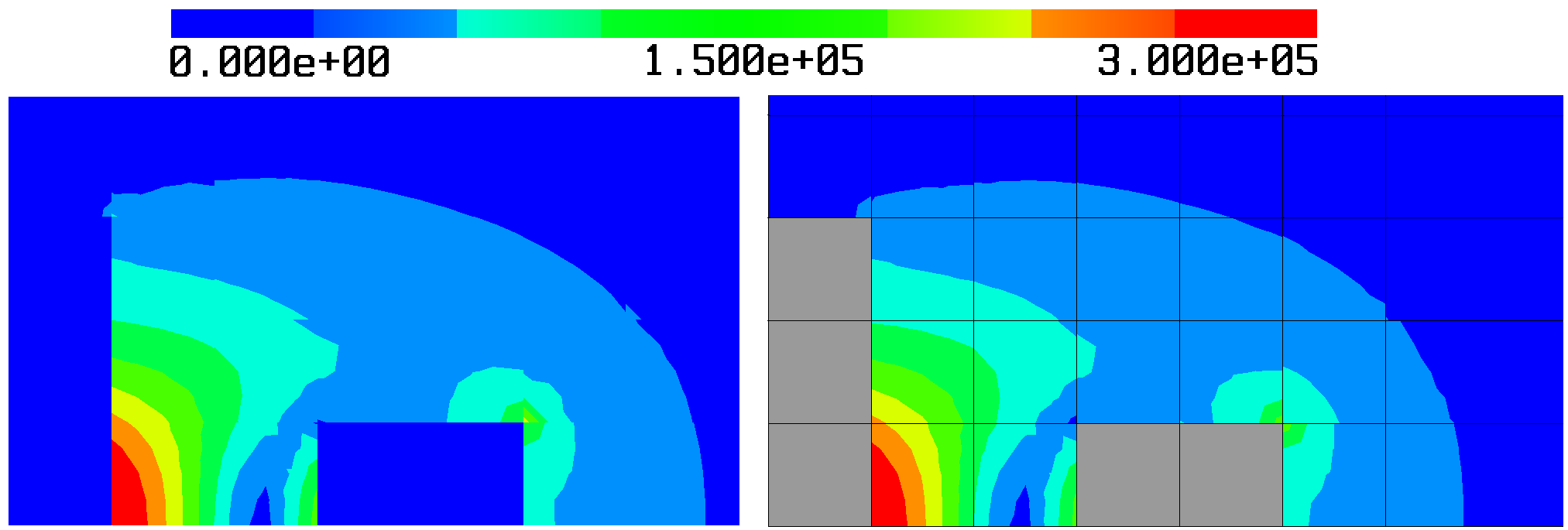}
\caption{The total magnetic flux density $\|\mathbf{B}\|$ in T (top) and the total current density $\|\mathbf{J}\|$ in $A/m^2$ (bottom) for the reference solution (left) and the effective interface solution (right). All results for a linear material, an excitation of 30 MA/$m^2$ and currents running different direction.}
\label{fig:differentdirection_linear}
\end{center}
\end{figure}

Here, the reference solution yields total losses of $46.41$mW and a total magnetic energy of $1.085$VA. By comparison the effective interface formulation gives losses of $46.39$mW (an error of $0.03$\%) and a total magnetic energy of $1.085$VA (an error of $0.0004$\%). As can be seen in \figurename~\ref{fig:differentdirection_linear}, the agreement is almost perfect also in a local sense.

In \ref{tab:errors} results are shown for both current constellations using a nonlinear material. It can be seen that the effective interface solution is able to produce highly accurate results up to highly saturated states.

\begin{table}
	\begin{center}
		\caption{Simulation Results}
		\begin{tabular}{c|ccc|ccc}
			$J$ & $Q(ref)$ & $Q(eff)$ & $err_Q$ & $P(ref)$ & $P(eff)$ & $err_P$ \\ 
			MA/$m^2$ & mVA & mVA & \% & mW & mW & \% \\ \hline 
			10 & 54.71 & 54.58  & 0.24 & 9.519  & 9.598 & 0.83  \\ 
			20 & 209.6 & 210.5  & 0.45 & 38.48  & 38.73 & 0.63  \\ 
			30 & 817.7 & 772.8  & 5.49 & 81.22  & 81.93 & 0.88  \\ \hline 
			10 & 60.04 & 60.07  & 0.04 & 7.406  & 7.484 & 1.05  \\ 
			20 & 246.4 & 249.1  & 1.11 & 29.47  & 29.57 & 0.34  \\ 
			30 & 916.0 & 870.9  & 4.92 & 57.35  & 57.89 & 0.94  \\ \hline 
		\end{tabular} 
		\label{tab:errors}
	\end{center}
	Total losses $P$ and reactive power $Q$ for the reference solution and the effective interface solution for a given current $J$, as well as their respective relative errors. The first block corresponds to currents running the same direction, the second block to currents running in different directions.
\end{table}

\begin{figure}
\begin{center}
\includegraphics[width=0.7\columnwidth]{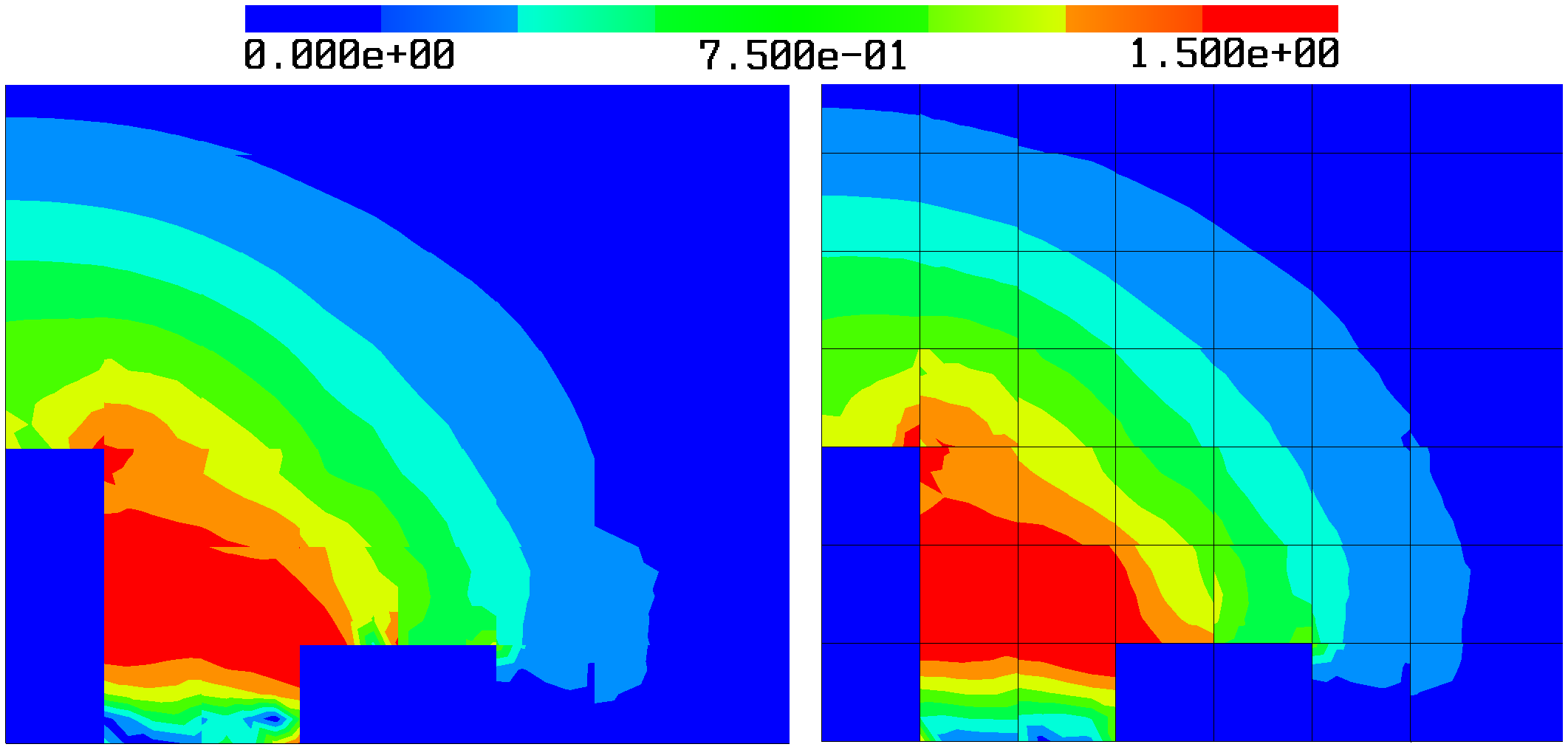}\\
\includegraphics[width=0.7\columnwidth]{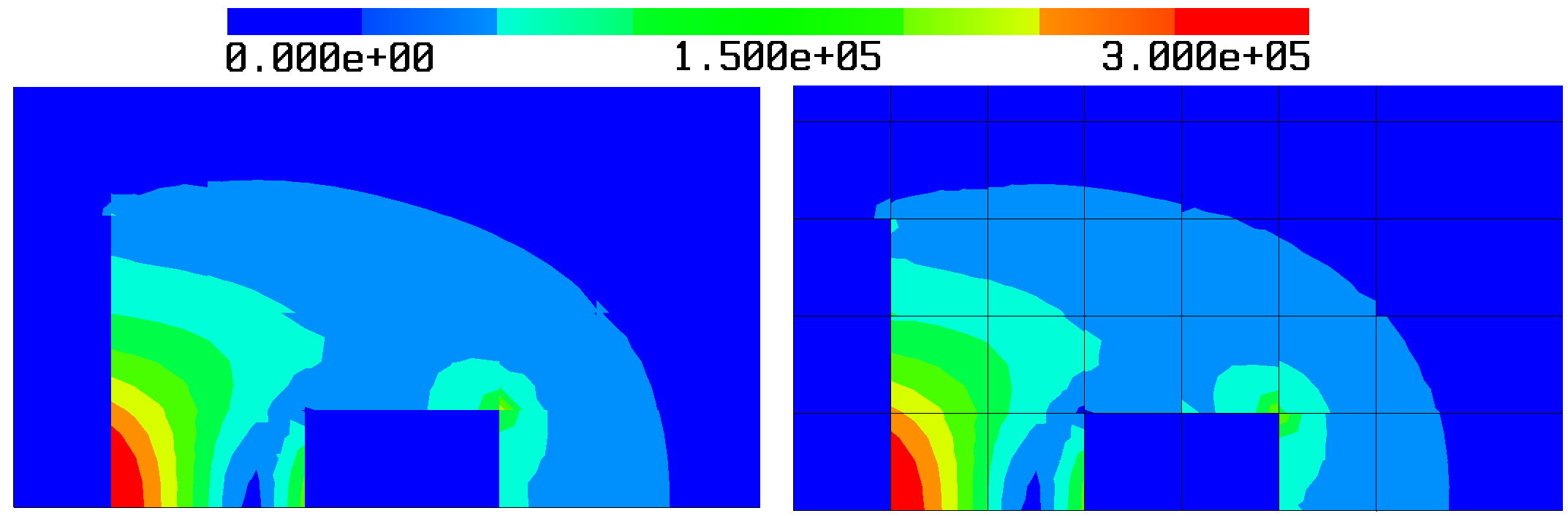}
\caption{The total magnetic flux density $\|\mathbf{B}\|$ in T (top) and the total current density $\|\mathbf{J}\|$ in $A/m^2$ (bottom) for the reference solution (left) and the effective interface solution (right). All results for a nonlinear material, an excitation of 30 MA/$m^2$ and currents running different direction.}
\label{fig:differentdirection_nonlinear}
\end{center}
\end{figure}

For nonlinear materials (\ref{eq:sol1D}) does not describe the correct solution of the cell problem anymore. However, as can be seen in \figurename~\ref{fig:differentdirection_nonlinear}, it still gives a reasonably good approximation of the local fields even for nonlinear materials and high saturation.

\section{Acknowledgments}
This work was supported by the Austrian Science Fund (FWF) under Project P 36395.

\bibliographystyle{elsarticle-num}
\bibliography{BIBLIOGRAPHY,Ref}

\end{document}